\documentclass[runningheads]{llncs}
\usepackage[utf8]{inputenc}
\usepackage[T1]{fontenc}
\usepackage{graphicx}
\usepackage{algorithm}
\usepackage{algorithmic}
\usepackage{amsmath}
\usepackage{amsfonts}
\usepackage{amssymb}
\usepackage{booktabs}
\usepackage{comment}
\usepackage{enumerate}
\usepackage{hyperref}
\usepackage{lscape}
\usepackage{longtable}
\usepackage{mathrsfs}
\usepackage{rotating}
\usepackage{color}
\usepackage{url}
\usepackage{nicefrac}
\usepackage{todonotes}
\usepackage{pgfplots}
\usepackage{subcaption}
\usepackage{nicefrac}
\usepackage{endnotes}
\pgfplotsset{compat=1.18}

\newcommand{\bfred}{\bf \color{red}} 
\newcommand{\bfgreen}{\it \color{green}} 
\newcommand{\calE}{\mathcal{E}} 
\newcommand{\Ne}{n} 
\newcommand{\calO}{\mathcal{O}} 
\newcommand{\No}{m} 
\newcommand{\calT}{\mathcal{T}} 
\newcommand{\calN}{\mathcal{N}} 
\newcommand{\Cspe}{\mathcal{C}_{\mathrm{spe}}} 
\newcommand{\C}{\mathcal{C}} 

\newcommand{\rev}[1]{\textcolor{black}{#1}}

\title{Fair and Dynamic Office Allocation: \rev{A Case Study}}
\titlerunning{Fair and Dynamic Allocation: A Case Study}
\author{
Lucie Galand\inst{1}\orcidID{0000-0002-7571-0395}
\and 
Cl\'ement W. Royer\inst{2}\orcidID{0000-0003-2452-2172}
\and 
Sonia Toubaline\inst{1}\orcidID{0009-0001-8647-8624}
\and
J\'er\^ome Lang\inst{1}\orcidID{0000-0001-6789-9573}
\and 
St\'ephane Airiau\inst{1}\orcidID{0000-0003-4669-7619}
}
\authorrunning{L. Galand et al.}
\date{}
\institute{
LAMSADE, CNRS, Universit\'e Paris Dauphine-PSL, Place du Mar\'echal de Lattre de Tassigny, 75016 Paris, France
\and 
Univ Gustave Eiffel, CNRS, LIGM, F-77454 Marne-la-Vall\'ee, France
}

\begin{document}

\maketitle

\begin{abstract}
\rev{The main building of Universit\'e Paris Dauphine-PSL is currently under reconstruction. 
Over the course of six years, a thousand of offices will be renovated,} and every individual will have to move at least once. The university is seeking an allocation rule for offices that is both fair and efficient.
This problem goes beyond the textbook fair allocation setup, since primary agents are groups of individuals (such as laboratories or departments) rather than individuals, while the utility of a group involves aggregation over time and over three criteria (number of moves, compression, gathering).
We propose a numerical study of this allocation problem based on integer linear programming. 
\rev{From each allocation, each group derives a cost (or equivalently, a utility) based on the combination of three criteria. These costs are combined into a collective cost based on various social welfare functions, especially weighted ordered weighted averages (WOWAs).}

\end{abstract}

\section{Introduction}
\label{sec:intro}

\rev{Universit\'e Paris Dauphine-PSL primary campus, located in the west end of Paris, is a single-building campus} with around 1000 offices (plus classrooms), occupied by individuals of various groups (mostly research laboratories and administrative services). The building undergoes a major reconstruction. The entire building, and therefore all offices, will be renovated at some point. The project consists of several planned phases, whose durations last between one and two years (they are known with some slight uncertainty due to the partial unpredictability of various events --- as always with construction works). The total duration is estimated to be around six years.

The university commissioned \rev{the authors as} a group of computer scientists with expertise in \rev{operations research 
and computational social choice} to help them. Given the initial and final stages, as well as the list of offices under renovation at each phase, the goal consists in finding a fair and efficient way of reallocating offices during renovation.

The problem \rev{belongs to an area that has received a lot of attention since the early 2000s, namely} {\em fair division of indivisible resources} (see \cite{BouveretCM16,AmanatidisABFLMVW23,LangRothe2024} for surveys). This field has largely over 500 references.
Yet, we are unable to apply (even with some simplifications) already studied models, mechanisms, or techniques, for the following reason: {\em our problem has several sources of complexity, each of which has been studied in isolation in the literature, and dealing with their combination is extremely complex.} Here are these sources of complexity:

\begin{enumerate}
\item {\em agents are structured in groups}, and it is important to treat similar groups as equally well as possible, in a fair manner. Fairness to groups has received significant attention. In a first stream of work, individual agents get their own share each but fairness properties are evaluated groupwise \cite{TodoLHMIY11,Conitzer_Freeman_Shah_Vaughan_2019,segal2019democratic,benabbou2019,AzizRey20,AleksandrovWalsh20,KYROPOULOU2020110,gross2023}. In a second research direction, goods are allocated to groups of agents and shared by the members of a group \cite{segal2019democratic,SUKSOMPONG201840}. Somewhat related to this second research line is fair division with externalities~\cite{Seddighin2021,FotakisGKP20}, where agents are partitioned in a network and care about the allocation of their neighbors, so the share allocated to an agent may affect the utilities of
other agents. \rev{Considering fairness both towards groups and individuals is an emerging topic of investigation~\cite{ScarlettTZ23,LucetBBM26}.}
A further source of complexity is that groups are heterogeneous and their sizes vary a lot.
\item {\em groups have complex preferences}, which
do not involve the exact offices allocated to them, but rather how many offices they will have at every phase, how frequently they will 
move (according to the duration between two moves), 
and even more importantly, how close their offices are throughout the renovation process. These preferences are thus {\em heavily non-additive}. While most of the research in fair division assumes additive preferences, still, there is an increasing body of work that aims at extending known notions and techniques to non-additive preferences \cite{Barman2020,Ghodsi2022,SEDDIGHIN2024104049,Chan2019,Plaut2020,Akrami2025}. However, most of these works make some assumptions, such as submodularity, that do not hold in our case study. Our valuations are neither submodular nor supermodular, and more broadly they do not belong to a well-known class of valuations. 
\item {\em allocation is dynamic}. We have to allocate offices over time with some uncertainty about the future, not only about duration of phases, but also about how groups will grow (or shrink), or even split (in one case). Added to other unforeseen events, these sources of uncertainty call for a dynamic, robust reallocation at the end of every phase, which falls into dynamic fair division. It includes online fair division, or how to dynamically allocate indivisible goods that arrive online (for surveys, see \cite{AleksandrovW20}, or Section 8.6 of \cite{AmanatidisABFLMVW23}), and, closer to our work, repeated fair division \cite{balan2011long,igarashi2023repeated}, where an allocation has to be found at each time point. The latter focuses on approximate long-run fairness notions such as bounded worst-case loss, hence their results are valid for long horizons, while our setting consists of a rather small number of phases.
\end{enumerate}

In addition to these sources of complexity, the {\em size} of our problem significantly exceeds the size of instances commonly considered in fair division (with some rare exceptions, such as course allocation, but with sufficiently simple models for the problem to be computationally tractable).

Overall, the multiple complexities and the size of our problem makes it impossible to reuse existing models and techniques, and make our work fall half-way between research and engineering. A recent paper \cite{comsocrd} expresses the need for publishing more articles on {\em computational social choice research and development}: this is exactly where our work falls.

\section{Problem setup}
\label{sec:pbdata}

In this section, we formalize our problem data in the language of resource allocation. As in every real-world problem, modeling choices must be made to achieve a trade-off between complexity (keep it realistic) and simplicity (make it tractable). We discuss each of those modeling choices below.

\subsection{Agents}
\label{subsec: agents}

The renovation plan affects university employees at the individual level, and also at a group level, where groups (from now on called {\em entities} to avoid confusion with research groups) are typically teaching or research departments. As a result, one could consider fairness criteria with respect to individuals, entities, or both.

Considering only individuals as primary agents would make it harder to handle global aspects of group satisfaction (having their members close as possible at all phases, and avoid its members moving at different times). In addition, considering individuals would increase the number of agents \rev{(from $27$ to around $2000$ in our case study)}, 
\rev{resulting in a problem with higher computational cost.} 
Finally, a significant number of individuals will leave or join the university during the six-year reconstruction period, which poses a number of modeling challenges that do not arise while considering entities.

Although considering individuals {\em and} entities increases our model capabilities (and, to the best of our knowledge, represents a paradigm that has not been studied before), it looks highly nontrivial to generalise fairness notions to this setting. Indeed, any definition of fairness must account for the fact individuals necessarily belong to entities. Besides, the computational difficulty of the problem would again increase by considering individual agents in addition to entity agents. 

Overall, considering entities not only makes the problem easier to solve, but it also \rev{facilitates the formulation of preferences}. On top of that all, entities in the real-world setting want to keep some level of control on the allocation process. As a decision-maker, it is more comfortable to propose an allocation to a entity as a whole (i.e. without considering individual allocations) than a detailed allocation to individuals. Such an allocation often obeys implicit or intangible rules (e.g. unspoken preferences when sharing offices). Furthermore, heads of entities can act as intermediary between the university and individuals, to facilitate expression of preferences and justification of allocations. 

The most important feature we need to know about entities is their size. However, some special entities have a special treatment (e.g., presidency, infirmary).

Formally, $\calE$ denotes the set of entities, and $\Ne$ their number (in our problem $\Ne = 27$, see Section~\ref{sec:results}). \rev{The size  $s_e$ of every entity $e$ is its number of members weighted by their seniority (as imposed by the university): 1 for a department chair, $\nicefrac12$ for an assistant professor, etc.}

\subsection{Goods and allocations}
\label{subsec:goods}

In our allocation problem, a good is a pair consisting of an office and a time interval during which it is allocated. A complete allocation consists of a set of offices allocated to each entity at every phase. Renovation is organized in $T$ time periods, or {\em phases}, identified as $\calT =\{1,\dots,T\}$, with lengths $\{\delta_t\}_{t \in \calT}$ (in our problem $T=8$). The duration of a phase may slightly evolve during the project (as renovation experiences delays). However, we do not account for this uncertainty in our model, but rather consider them fixed at solving time.

We denote by $\calO$ the set of offices, and by $\No$ the number of offices. Each office has a capacity
of $2$ (recall that individuals count for at most $1$). 
For every phase $t \in \calT$, $\calO_t \subset \calO$ is the set of available offices at time period $t$ (that is, those that are not undergoing renovation). \rev{Allocations at times $1$ and $T$ are fixed.}

Finally, each office is associated with a location in the building.
\rev{$\calN(o)$ is the set of {\em neighbor offices} of office $o$ (those that are directly on its left, right, or facing it across the corridor).}
\rev{An {\em allocation} is defined as} a set of variables $X \in \{0,1\}^{\Ne \times \No \times T}$, where $X_{eot} = 1$ means that office $o$ is allocated to entity $e$ at phase $t$.
In the next section, we describe how the quality of an allocation is assessed from an entity perspective. \rev{This quality depends on the final allocation $\{X_{eo}^{fin}\} \in \{0,1\}^{\Ne \times \No}$, that has been fixed prior to the renovation.}

\subsection{Preferences}\label{subsec:preferences}

Usual fair division models assume that agents have additive utilities, i.e. that their utilities for a given allocation corresponds to the sum of their utilities for the goods in that allocation. This assumption does not hold at all to our setting. Instead, the preferences of an entity are obtained through the aggregation of three (cost) criteria:

\begin{enumerate}
\item {\em Number of moves}: $M_e(X)$ represents the total number of \emph{moves} undergone by $e$ through the renovation process given allocation $X$. We decompose these moves over time periods, so that the number of moves for entity $e$ at time $t \in \{1,\dots,T-1\}$ is
\begin{equation}
\label{eq:MeX}
    M_e(X) := \rev{\frac{1}{T-1}} \sum_{t=1}^{T-1}  \sum_{o \in \calO} 
    \frac{\left|X_{eot}-X_{eo(t+1)}\right|}{2\sum_{o \in \calO} X^{fin}_{eo}},
\end{equation}
where the factors $1/(2\sum_{o \in \calO} X^{fin}_{eo})$ and \rev{$1/(T-1)$} guarantee that $M_e(X) \in [0,1]$.

\item \emph{Compression}: $C_e$ represents the \emph{compression} of the entity, defined as the fraction of allocated offices over the number of offices at the final phase  $\sum_{o \in \calO} X^{fin}_{eo}$ (which itself is proportional to the entity size):
\begin{equation}
\label{eq:CeX}
    C_e(X) := 1 - \frac{1}{\sum_{t \in \calT} \delta_t} \sum_{t \in \calT}  
    \delta_t \frac{\sum_{o \in \calO_t} X_{eot}}{\sum_{o \in \calO} X^{fin}_{eo} } 
\end{equation}

\item \emph{Dispersion}: $D_e$ represents the \emph{dispersion} of the entity, i.e. the spread of allocated offices at each phase. There are several possible choices for measuring dispersion. Arguably the most natural choice consists in evaluating the maximum distance between two offices within the entity. However, the resulting formulation requires to add additional variables to represent those distances, resulting in an integer linear program prone to combinatorial explosion. We thus rely on a simpler and more computationally tractable formula, based on the number of out-of-entity neighbors:
\begin{equation}
\label{eq:DeX}
    D_e(X) := \frac{1}{T\, \rev{\sum_{o \in \calO} X^{fin}_{eo}}}\sum_{t \in \calT} \sum_{o \in \calO_t} 
    \rev{X_{eot}\,\frac{\sum_{o' \in \calN(o)} (1-X_{eo't})}{|\calN(o)|}}.
\end{equation}
The formula~\eqref{eq:DeX} is easy to compute given the neighborhood structure described in Section~\eqref{subsec:goods} and does not require to introduce additional variables.
\rev{To illustrate the formula~\eqref{eq:DeX}, we represent below a hallway of the university where offices belong to two entities $e$ and $e'$ (in red and green, respectively).  Two offices are neighbours if they face each other (e.g., B509 and B510) or are next to each other (e.g., B509 and B511).}

$$
\begin{array}{|c|c|c|c|c|c|c|}
    \hline
      \bfred B507 & \bfred B509 & \bfred  B511 & \bfred B513 & \bfred B515& \bfgreen B517 \\ 
      \hline 
     \multicolumn{6}{|c|}{\ } \\
    \hline
      \bfred B508 & \bfgreen  B510 & \bfgreen B512 &  \bfgreen B514 & \bfgreen B516 & \bfgreen B518\\ 
     \hline
\end{array}
$$
\rev{
Assuming $T=1$ so that this is the final allocation, we have $D_e(X)=D_{e'}(X)= (1/6) \times \left(3(1/3) + 2/3 + 1/2\right) = 13/36$. By swapping (B510,B512) with (B513,B515), however, we would have obtained a lower dispersion value of   
$(1/6)\times 2(1/3)=2/18=4/36$ for both entities.
}
\end{enumerate}

Given the three criteria above, we define the cost 
$f_e: \{0,1\}^{\Ne \times \No \times T} \rightarrow [0,1]$ of entity $e \in \calE$ corresponding 
to an allocation $X \in \{0,1\}^{\Ne \times \No \times T}$ as
\begin{equation}
\label{eq:coste}
    f_e(X) := \lambda_M M_e(X) + \lambda_C C_e(X) + \lambda_D D_e(X),
\end{equation}
where $\lambda_M,\lambda_C,\lambda_D$ are nonnegative weights such that $\lambda_M+\lambda_C+\lambda_D=1$. The cost function thus aggregates three objectives described below. 
\rev{Almost everywhere in the paper, we work with costs (to be minimized), except in some places where we switch to utilities (to be maximized), because the notion of Nash social welfare (to be defined shortly) works only for utility maximizing and not for cost minimizing. Given an allocation $X$, if $f_e(X) \in [0,1]$ denote the cost function for entity $e$ for any $i \in \{1,\dots,N\}$, then the corresponding utility is $u_e(X) = 1-f_e(X)$.}

\subsection{Preference aggregation}\label{subsec:aggregation}

Now we \rev{discuss fairness criteria for allocations}.  
A family of fairness notions which the recent literature  focuses {\em envy-freeness} and it variants. An allocation is envy-free if no agent would prefer the share of another agent to their own. As envy-freeness is very strong and \rev{often conflicts with} with Pareto-efficiency, various relaxations have been considered.
These notions have been adapted to weighted agents, where an agent's weight represents its importance (here its size). 
However, the multiple challenges posed by our problem prevent us from relying on these concepts. First, due to  the heavily nonadditive preferences \rev{(costs or utilities)} of our agents, envy-freeness (and thus its relaxations) would represent a weak guarantee as it would not be coupled with a strong efficiency notion. Secondly, finding a Pareto-efficient envy-free allocation is computationally very hard under nonadditive preferences~\cite{BouveretL08}, and even harder when considering the \rev{spatial and} temporal components of allocations.

The other well-known family of fairness criteria is based upon {\em maximizing some notion of social welfare}, defined by aggregating the agents' utilities. Notions of social welfare differ in their trade-off between efficiency and fairness. Utilitarian social welfare (sum of agents' utilities) is completely on the efficiency side, while egalitarian social welfare (minimum of agents' utilities) completely on the fairness side. There exists a continuum of notions in-between, \rev{including} Nash social welfare (product of agents' utilities), and they can all be adapted to weighted agents.

\rev{The weighted Nash product corresponding to these utilities is defined by
\begin{equation}
\label{eq:wNP}
\mbox{wNP}(f_1(X),\ldots,f_n(X))=\Pi_{i=1}^n (1 - f_i(X))^{p_i},
\end{equation}
where $p = (p_1,\dots,p_n)$ is a fixed importance vector. Maximizing~\eqref{eq:wNP}, i.e. maximizing \emph{Nash social welfare}~\cite{CaragiannisKMPS19}, would lead to an allocation with fairness and efficiency guarantees. However, the solution of this maximization problem is hard to compute even with additive utilities (see \cite{NguyenRothe26} for a survey).
In our case, the number of variables as well as the various sources of problem complexity make this optimization problem too expensive to solve. 
}

\rev{For this reason, we will consider notions of social welfare that allows for easier computation while still offering good fairness and efficiency guarantees.}

\rev{The general formulation of our office allocation problem is a multi-agent \emph{minimization}} problem defined by \begin{equation}
\label{eq:pbOA}
    (\mathcal{P}): \underset{X \in \C}\min \; F(f_1(X),f_2(X), \ldots, f_n(X))
    \end{equation}
	
where \rev{$\C$ is a set of constraints for allocation $X$} and $F:[0,1]^n \rightarrow [0,1]$ is an aggregation function that evaluates the fairness of the allocation.

We start by the standard utilitarian setting. Given a weight vector $p=(p_1,\ldots,p_n)$, such that $\sum_i p_i =1$ and $p_i\geq 0$ for all $i \in N$, that represents the relative importance of entities, 
the weighted sum (WS) of the cost functions is defined as
\rev{
\begin{equation}
\label{eq:FWS}
    F_U(f_1(X), \ldots, f_n(X)) =
    WS(f_1(X), \ldots, f_n(X))
    = \sum_{i \in N} p_i f_i(X).
\end{equation}
}

The {\em egalitarian} setting considers the worst cost over all entities:
\begin{equation*}
    F_E(f_1(X), \ldots, f_n(X)) = \max_{i \in N} f_i(X).
\end{equation*}

{\em Ordered Weighted Averages} (OWAs) \cite{Yager1988} offer a continuum of aggregation functions between utilitarianism and egalitarianism. 
As far as we know, OWAs have only been considered in the context of fair division in~\cite{shams2021minimizing}.
Given a weight vector $\omega=(\omega_1,\ldots,\omega_n)$ \rev{with $\sum_i \omega_i = 1$}, the \rev{OWA$_\omega$} operator is defined as follows:
\begin{equation*} 
    \mbox{OWA}_\omega(f_1(X), \ldots, f_n(X)) 
    = \underset{i \in N}\sum \omega_i \; f_{\tau(i)}(X),
\end{equation*}
where $\tau$ is a permutation of $N$ such that $f_{\tau(1)}(X) \geq f_{\tau(2)}(X) \geq \ldots \geq f_{\tau(n)}(X)$. OWAs \rev{generalize several aggregation operators such as egalitarianism  
(max operator $F_E$, obtained with $\omega=(1,0,\ldots,0)$) and utilitarianism (mean, obtained with $\omega=(\nicefrac{1}{n},\ldots,\nicefrac{1}{n})$)). Inbetween, OWAs with
nonincreasing weights ($\omega_1 \geq \omega_2 \geq \ldots \geq \omega_n$) offer a family of fair aggregation operators between utilitarianism and egalitarianism.}

\rev{However,  OWAs fail to capture the relative importance (or weight) of entities and therefore fit only poorly our setting, where the size of entities varies considerably (from 3 to 118).}
Thus, we rely on a generalization of OWAs, namely {\em weighted OWAs} (WOWAs) \cite{Torra1997}, that combine the fairness guarantees of OWAs with entity-specific importance weights.

Given a vector of importance weights $p=(p_1, p_2,\ldots,p_n)$ with $\sum_{i=1}^n p_i =1$ and $p_i\geq 0$ for $i \in N$, and a vector of 
\rev{OWA}
weights  $\omega=(\omega_1,\ldots,\omega_n)$ with $\sum_{i=1}^n \omega_i =1$ and $\omega_i\geq 0$ for $i \in N$, the \rev{WOWA$_{p,\omega}$} operator associated with $p$ and $\omega$ is defined as follows:
\begin{equation*}
    \mbox{WOWA}_{p,\omega}(f_1(X), \ldots, f_n(X))
    =\sum_{i=1}^n \left(\omega^*\left(\underset{k \leq i}\sum p_{\tau(k)}\right) 
    - \omega^*\left(\underset{k < i}\sum p_{\tau(k)}\right)\right) \; f_{\tau(i)}(X)
\end{equation*}	
where $\omega^*$ is an increasing function interpolating points $\left(\nicefrac{i}{n},\underset{k \leq i}\sum \omega_k\right)$ together with point $(0,0)$ and $\tau$ is the ordering permutation for $f$. Hence, $\omega^*$ is a linear piecewise function with $\omega^*\left(\nicefrac{i}{n}\right) = \underset{k \leq i}\sum \omega_k$. 
In our problem, importance weights $p_i$ are simply the (normalized) entity sizes, while \rev{OWA} weights $\omega_j$ indicate a desired level of fairness (we provide detailed values in Section~\ref{subsec:compnum}). The interest of WOWAs is illustrated on the example below.

\begin{example}
\label{ex:compWOWA}
Consider two cost vectors $f=(0.5,0.2,0.4)$ and $f'=(0.2,0.4,0.5)$, and let
$p=(0.5,0.2,0.3)$, indicating that the \rev{largest} cost ($f_1$) is more important than the other two. Since $f$ and $f'$ consist of the same values in different order, an OWA operator is not able to discriminate between these two vectors, whereas $f'$ has a better performance on the most important cost. \rev{We now compute the WOWA values corresponding to} $f$ and $f'$. By definition, the function $\omega^*$ satisfies $\omega^*(0) = 0$, $\omega^*(\frac{1}{3}) = \omega_1= 0.6$, $\omega^*(\frac{2}{3}) = \omega_1 + \omega_2 = 0.9$, and $\omega^*(1)=1$. Since $\omega^*$ is linear within each interval $\left[\frac{i}{3},\frac{i+1}{3}\right]$, its closed-form expression is
\begin{equation*}
    \omega^*(\alpha)=
    \begin{cases}
        0.6\alpha / \frac{1}{3} & \text{for } 0 \le \alpha \le \frac{1}{3},\\[4pt]
        0.6 + 0.3(\alpha-\frac{1}{3})/\frac{1}{3} & \text{for } \frac{1}{3} \le \alpha \le \frac{2}{3},\\[4pt]
        0.9 + 0.1(\alpha-\frac{2}{3})/\frac{1}{3} & \text{for } \frac{2}{3} \le \alpha \le 1
    \end{cases}
\end{equation*}
It follows that WOWA$_{p,\omega}(f)=(\omega^*(0.5)-\omega^*(0))\times 0.5 + (\omega^*(0.8)-\omega^*(0.5))\times 0.4 + (\omega^*(1)-\omega^*(0.8))\times 0.2 = 0.75 \times 0.5 + (0.94-0.75)\times 0.4 + (1-0.94)\times 0.2 = 0.463$, and WOWA$_{p,\omega}(f')=\omega^*(0.3)-\omega^*(0))\times 0.5 + (\omega^*(0.5)-\omega^*(0.3))\times 0.4 + (\omega^*(1)-\omega^*(0.5))\times 0.2 = 0.404$, and thus \rev{$f'$ has a better evaluation than $f$.}

Another way
to compute WOWA values consists in duplicating the values of the cost-vector according to their relative importance given in $p$, and compute the OWA value of the obtained vector. For vector $f'$ for example, it amounts to define a vector $\bar{f'}=(0.2,0.2,0.2,0.2,0.2,0.4,0.4,0.5,0.5,0.5)$ where the first cost $0.2$ is duplicated five times since $p_1 = 0.5$. The application of OWA with a 3-dimensional \rev{OWA} 
weight vector $\omega$ then consists in associating $\omega_1$ with the average of the $\frac{10}{3}$ largest values of $\bar{f'}$, and $\omega_2$ with the average of the $\frac{10}{3}$ second largest values of $\bar{f'}$ and so on. The value is then OWA$_\omega(\bar{f'})=\frac{0.5+\frac{1}{3}\times 0.4}{\frac{10}{3}} \times 0.6 + \frac{\frac{5}{3}\times 0.4 + \frac{5}{3}\times 0.2}{\frac{10}{3}}\times 0.3 +\frac{\frac{10}{3}\times 0.2}{\frac{10}{3}}\times 0.1 =0.404$, which is \rev{equal to WOWA$_{p,\omega}(f')$}.
\end{example}

\rev{WOWAs strictly generalize OWAs (when all importance weights are equal), weighted sums (when $\omega^*$ is the identity mapping and $\omega = (\nicefrac{1}{n}, \ldots, \nicefrac{1}{n}$)). They}
can model more complex relationships between \rev{OWA} and importance weights. We will thus leverage the modeling power of WOWAs to build our allocation problem in the next section.
	
\section{\rev{Mixed Integer} Linear programming \rev{(MILP)} formulation}
\label{sec:lp}

In this section, \rev{we show how our problem can be formulated as a mixed integer linear program}. We begin by 
describing the variables and constraints, then detail how the objective function is constructed from 
utilities and aggregation operators.

\subsection{Problem variables and constraints}
\label{subsec:varcons}

\rev{Our main variables are binary variables $\{X_{eot}\}_{e \in \calE,o \in \calO, t \in \calT} \in \{0,1\}^{\Ne \times \No \times T}$, where} $X_{eot}$ represents whether or not office $o$ is allocated to entity $e$ at time period $t$. 

    The \rev{objective} function~\eqref{eq:MeX} is nonlinear in the coefficients of $X$ due to the absolute value, but it can be reformulated as an equivalent linear objective \rev{using McCormick linearization~\cite{MccormickGarth76}.} Indeed, consider the variables 
    $Y \in \{0,1\}^{\Ne \times \No \times (T-1)}$ given by
    \begin{equation}
    \label{eq:Y}
        \forall (e,o,t) \in \calE \times \calO \times \{1,\dots,T-1\}, 
        \qquad 
        Y_{eot}:= X_{eot}\,X_{eo(t+1)}.
    \end{equation}
    Using these variables, the function~\eqref{eq:MeX} can be rewritten as 
    \begin{equation}
    \label{eq:MeXY}
        M_e(X,Y) = \frac{1}{\rev{T-1}} \sum_{t=1}^{T-1} \sum_{o \in \calO} 
        \frac{X_{eot}+X_{eo(t+1)}-2 Y_{eot}}{2\sum_{o \in \calO} X^{fin}_{eo}}
    \end{equation}

    and thus the function becomes linear in $X,Y$, so that the problem can be solved jointly over $X$ and $Y$, provided $Y$ satisfies the following constraints
    \begin{equation}
    \label{eq:consY}
        \forall (e,o,t) \in \calE \times \calO \times \{1,\dots,T-1\}, 
        \qquad 
        \left\{
            \begin{array}{lll}
                Y_{eot} &\ge &X_{eot}+X_{eo(t+1)}-1 \\
                Y_{eot} &\le &\tfrac{1}{2}\left(X_{eot}+X_{eo(t+1)}\right).
            \end{array}
        \right.
    \end{equation}

The constraints of our problem can be divided into two sets. \rev{Type 1 constraints} are generic, in the sense that they
would apply to other \rev{similar} allocation problems. 
Those generic constraints are listed below.

\begin{enumerate}[i)]
    \item An office can be allocated to at most one entity at every time period:
    \begin{equation}
    \label{eq:1office1entity}
        \sum_{e \in \calE} X_{eot}  \le 1 \qquad \forall o \in \calO, \forall t \in \calT.
    \end{equation}
    \item The entity should fit into its allocated offices at every time period:
    \begin{equation}
    \label{eq:entitysizefits}
       \rev{2 \sum_{o \in \calO} X_{eot} \ge s_e} \qquad \forall e \in \calE, \forall t \in \calT.
    \end{equation}
    \item An entity cannot receive more offices than in the final allocation:
    \begin{equation}
    \label{eq:entitymaxfinal}
        \sum_{o \in \calO} X_{eot} \le \sum_{o \in \calO} X^{\mathrm{fin}}_{eo} 
        \qquad \forall e \in \calE, \forall t \in \calT.
    \end{equation}
    \item Offices in renovation cannot be allocated to an entity:
    \begin{equation}
    \label{eq:officeinrenov}
        \sum_{o \in \calO \setminus \calO_t} \sum_{e \in \calE} X_{eot} = 0 
        \qquad \forall t \in \calT.
    \end{equation}
    \item The initial allocation is fixed to $X^{\mathrm{ini}} \in \{0,1\}^{\Ne \times \No}$:
    \begin{equation}
    \label{eq:initalloc}
        X_{eo1} = X^{\mathrm{ini}}_{eo} \qquad \forall e \in \calE,\ \forall o \in \calO.
    \end{equation}
    \item The final allocation is fixed to $X^{\mathrm{fin}} \in \{0,1\}^{\Ne \times \No}$:
    \begin{equation}
    \label{eq:finalalloc}
        X_{eoT} = X^{\mathrm{fin}}_{eo} \qquad \forall e \in \calE,\ \forall o \in \calO.
    \end{equation}
\end{enumerate}

\rev{Type 2} constraints are \rev{domain-specific requirements. In our case study, we only 
have $10$ constraints of that nature, that were not part of the original problem description, but were gradually added after back-and-forth exchanges with the university.}

\begin{example}
\label{ex:consinfirmary}
    The infirmary must stay on the ground floor at all time periods. If $e_I \in \calE$ denotes 
    the infirmary and $\calO_g$ denotes the offices at ground level, the constraint can be written 
    as
    \begin{equation}
    \label{eq:infirmary}
        \sum_{o \in \calO_t \cap (\calO \setminus \calO_g)} X_{e_I ot} = 0 
        \qquad \forall t \in \calT.
    \end{equation}
\end{example}

\rev{For simplicity, in the rest of this paper, we gather Type 2 constraints into the set of constraints}
\begin{equation}
\label{eq:specificcons}
    X \in \Cspe \subset \{0,1\}^{\Ne \times \No \times T},
\end{equation}
where we assume that $\Cspe$ can be described using linear equalities and inequalities.

\subsection{Objective function} 
\label{subsec:obj}

As explained in Section~\ref{subsec:preferences}, we aim at solving the office allocation problem \eqref{eq:pbOA} using WOWAs to aggregate the cost functions of the entities. The importance weights vector $p$ is defined according to the size of the entities.
As explained in~\cite{OGRYCZAK2009915}, the dimension of the OWA weight vector $\omega$ need not coincide with that of the importance weight vector $p$, that is with the number of entities.
In the rest of the paper, we thus \rev{generalize the setup of Section~\ref{subsec:preferences} and let $q\ge1$} denote the dimension of $\omega$. 
Due to the use of a permutation in their definition, WOWA operators are not linear. However, a linear programming formulation of the maximization of a risk-averse WOWA operator has been proposed in~\cite{OGRYCZAK2009915} and studied \rev{further} in \cite{KaperskiZP16}. It relies on an alternate formulation of the WOWA operator. Given a $n$-dimensional importance weights vector $p=(p_1, p_2,\ldots,p_n)$ with $\sum_{i=1}^n p_i =1$ and $p_i\geq 0$ for $i \in N$, and a $q$-dimensional OWA weights vector $\omega=(\omega_1,\ldots,\omega_q)$ with $\sum_{i=1}^q \omega_i =1$ and $\omega_i\geq 0$ for every $i$, the WOWA operator can be defined as follows:
	
\begin{equation}
\label{eq:WOWA}
	\mbox{WOWA}_{p,\omega}(f_1(X), \ldots, f_n(X)) 
	= q \sum_{i=1}^q (\omega_i - \omega_{i+1})L\left(f(X),p,\frac{i}{q}\right) 
\end{equation}
with $\omega_{q+1}=0$, $f(X)=(f_1(X), \ldots, f_n(X))$ and 
\begin{equation}
\label{eq:L}
	L\left(f(X),p,\frac{i}{q}\right) 
	= \max\left\{ 
	    \sum_{j=1}^n f_j(X)\rev{v_j}
	    \ :\ \sum_{j=1}^n \rev{v_j} = \frac{i}{q}, 0\leq \rev{v_j} \leq p_j \; \forall j \in N
	\right\}
\end{equation}	
for any integer $1 \le i \le q$. The function~\eqref{eq:L} represents the average of the $i/q$-th largest cost fraction of $f(X)$.

Given a vector $f(X)$, the value $L(f(X),p,\frac{i}{q})$ can be computed by solving its linear programming formulation~(\ref{eq:L}). However, when $f(X)$ is a variable, the problem is no longer linear. To overcome this issue, one considers the dual of~(\ref{eq:L}). Let $r_i$ be the dual variable that corresponds to the equation $\sum_{j=1}^n \rev{v_j} = \frac{i}{q}$ and $d^i_j$ be the dual variables corresponding to the inequalities $\rev{v_j} \leq p_j$ for all $j$. The dual formulation of $L(f(X),p,\frac{i}{q})$ is then
\begin{equation*}
    L(f(X),p,\frac{i}{q}) 
    = \min\left\{ \frac{i}{q} r_i + \sum_{j=1}^n p_j d^i_j
    \ :\ 
    \sum_{j=1}^n p_j d^i_j \geq \frac{i}{q}, 0 \leq d^i_j \leq f_j(X) \;\forall j \in N
    \right\}
\end{equation*}	

As shown in~\cite{OGRYCZAK2009915}, with non-increasing OWA weights $\omega$ ($\omega_i \geq \omega_{i+1}$) WOWA is a piecewise linear convex function of $f(X)$. It follows that problem~\eqref{eq:pbOA} can be formulated as the mixed integer linear program:
\[
    (\mathcal{P})\ 
    \left\{
        \begin{aligned}
            \min &\sum^q_{i=1} q (\omega_i - \omega_{i+1}) ( \frac{i}{q} r_i + \sum_{j=1}^n p_j d^i_j) \\
            & d^i_j + r_i \geq f_j(X) &\forall i \in \{1,\ldots,q\}, j \in N\\
        	& d^i_j \geq 0, r_i \mbox{ unrestricted} & \forall i \in \{1,\ldots,q\}, j \in N\\
	        & X \in \C
        \end{aligned}
   \right.
\]
where $\C$ combines all constraints expressed above.

\section{Numerical results}
\label{sec:results}

In this section, we \rev{apply several models to our case study at Universit\'e Paris Dauphine - PSL. 
The university consists of $|\calE|=27$ entities with sizes ranging between $3$ (athletics) to $118$ (a research department) and $|\calO|=1023$. At every period $t$, the number of available offices $|\calO_t|$ is around 600, except for the initial and final times where $|\calO_t| \approx 900$.}\footnote{Note that some offices disappear or appear during renovation, hence the fact that not all offices are available at a given time period.} 
\rev{We present below results obtained using weighted sum (WS), weighted Nash product (wNP), egalitarianism (Max), and several OWA and WOWAs as our aggregation functions. We use three different versions of WOWA (WOWA$_3$, WOWA$_{10}$, WOWA$_n$) corresponding to $q \in \{3,10,n\}$, respectively, in order to evaluate the impact of the number of points defining the \rev{interpolation} function $\omega^*$ of WOWA.}
\rev{We first discuss implementation details, then report several metrics of efficiency, fairness, as well as running times.}

\subsection{Implementation choices}
\label{subsec:compnum}

\paragraph{MIP formulations.}

\rev{Except for WS, the objective function of the various MIP formulations, depending on the aggregation function being optimized, is nonlinear. 
The linearization of WOWAs presented in Section~\ref{subsec:obj} applies to OWA and the Max operator, since these are special cases of WOWA. For these aggregation functions, the problem is 
thus reformulated as a mixed-integer linear program.
Meanwhile, maximizing wNP can be formulated as a concave maximization problem with the objective function $\max \log(\mbox{wNP}(f(X))$, which amounts to maximizing a weighted sum of logarithmic terms. This results in a mixed-integer \emph{nonlinear} formulation, that can be tackled using the latest versions of Gurobi, albeit at a higher computational cost (see running times below).}

Note that all tested formulations yield similar problem dimensions both in terms of variables 
(around 477000) and constraints (around 806000). The largest formulation has about 2000 more variables and 2000 more constraints than the smallest one.

\paragraph{Weighting vectors.}

\rev{Our models rely on two weighting vectors, namely the weights $\lambda_M$, $\lambda_C$, and $\lambda_D$ assigned to the three criteria on one hand, and the weights $\omega$ associated with the ordering of the costs in the WOWA and OWA aggregators on the other hand. 
Following discussions with the head of the university, we concluded that compression is more important than the number of moves, which is itself more important than the dispersion of entities. These discussions lead us to set $\lambda_M = 0.3$, $\lambda_C = 0.5$, and $\lambda_D = 0.2$ to reflect the relative importance of the three criteria.}
\rev{Meanwhile, we consider the following choices for $\omega$:}
\begin{itemize}
    \item egalitarianistic: $\omega_E = (1, 0, \ldots, 0)$  
    \item utilitarianistic: $\omega_U = (1/n, \ldots, 1/n)$  
    \item harmonic:  
    $\omega_H = \left(
        \frac{H_q}{\sum_{i=1}^q H_i},\frac{H_{q-1}}{\sum_{i=1}^q H_i},\ldots,
        \frac{H_1}{\sum_{i=1}^q H_i}  \right)$
        where $H_i$ is the $i^{th}$ harmonic number defined by $H_i = \sum_{j=1}^i \nicefrac{1}{j}$.
\end{itemize}

Egalitarianism and utilitarianism are two extreme choices, leading to minimizing respectively the worst cost over all entities (independently of their weight) and minimizing the weighted sum of costs. 
Harmonic weights are a sweet spot inbetween, ensuring a good tradeoff between fairness and efficiency \cite{Montero1997}. 

\paragraph{Computational settings.}

\rev{All experiments were conducted on a server equipped with AMD EPYC 7702 64-Core Processor, 128GB of RAM, and running Debian GNU/Linux 13. The mathematical formulations were implemented in Python and solved using Gurobi Optimizer 12.0.2 with a time limit of 24 hours, using four threads.}
\rev{For all aggregation operators tested, solving the problem to optimality was not achieved after five days of computation. 
Therefore, we performed our experiments with a target optimality gap of \rev{3}$\%$, which is considered satisfactory by the university and can be obtained in several hours. We report the wall-clock time required by the solver to find a solution within this gap. When multiple threads are available, the solver can exploit parallelization strategies to speed up the computation. Since we allow the use of four threads in our experiments, we also report the CPU time, as it provides an indication of the actual computational resources used.}

\subsection{Results}
\label{subsec:compreal}

\rev{Fairness and efficiency of the obtained solutions are assessed using several indicators. Fairness is measured by the weighted Gini coefficient $G$~\cite{GiniWiki}, defined by:}
\[
G(X)=\frac{\displaystyle\sum_{i=1}^{n}\sum_{j=1}^{n}
p_ip_j|f_j(X)-f_i(X)|}
{2\displaystyle\sum_{i=1}^{n}p_i (1-f_i(X))}
\]

\rev{The weighted Gini coefficient ranges from $0$ (perfect equality) to $1$ (maximal inequality).
Efficiency is evaluated using the weighted mean of the entities' utilities.
We also consider the {\em weighted} median,
defined as the smallest utility level such that the cumulated weight of the entities having at most this utility level reaches 50\%. The weighted median and the weighted Nash product (wNP) provide complementary measures of both efficiency and fairness.}

The results are summarized in Table~\ref{tab:results}, which reports running times and final optimality gaps 
as well as the \rev{weighted} mean utility, weighted median, weighted Gini coefficient, and weighted Nash product of the entities’ utilities.
\rev{WS is the weighted sum}
(utilitarianism). Max is the egalitarian aggregation function.
OWA and \rev{WOWAs}
are defined using the weighting vector $\omega_H$.

\begin{table}[!h]
\centering
\begin{center}
\begin{tabular}{lccccccc}
\toprule
Aggregator & Mean & Median & Gini & wNP & Gap & Time (s) & CPU time (s) \\
\midrule
WS          & 0.750 & {\bf 0.783} & 0.061 & 0.745 & 0.026 & {\bf 1288} & 3822 \\
wNP         &  {\bf 0.751} & 0.780 & 0.054 & {\bf 0.747} & {\bf 0.024} & 74698 & 172966 \\
WOWA$_3$    &  0.745 & 0.773 & 0.040 & 0.743 & 0.030 & 2352 & {\bf 3433}\\
WOWA$_{10}$ &  0.745 & 0.765 & 0.036 & 0.743 & 0.027 & 2489 & 3920 \\
WOWA$_{n}$  &  0.745 & 0.772 & 0.039 & 0.743 & 0.029 & 2720 & 3488 \\ 
OWA         &  0.738 & 0.739 & 0.048 & 0.735 & 0.030 & 75362 & 81511 \\
Max         &  0.704 & 0.701 & {\bf 0.005} & 0.704 & 0.059 & TO & 295780 \\
\bottomrule
\end{tabular}
\end{center}
\caption{Efficiency, fairness, \rev{and computational} metrics for various aggregation operators, \rev{with a target optimality gap of 3\%}. The wall-clock time limit is $24$ hours$=86400$s, TO indicates that this limit has been reached. 
$\lambda_M=0.3$, $\lambda_C=0.5$ and $\lambda_D=0.2$. Best values are in bold.}\label{tab:results}
\end{table}

\rev{
Overall, all aggregation operators yield good-quality solutions in terms of weighted mean and weighted Nash product.
WS has the lowest wall-clock running time, whereas its CPU time is similar to those of the WOWA formulations.  
However, WS performs poorly on the Gini coefficient and similarly to WOWAs on wNP.  
At the opposite extreme, Max achieves by far the lowest Gini coefficient, but this comes at the expense of both overall utility and computational efficiency: it yields the lowest mean utility, weighted median and wNP among all formulations, and proves extremely difficult to solve — the 24-hour time limit is reached with an optimality gap above 5\%, 
with a total CPU time exceeding 82 hours. 
More generally, OWA operators (including Max), in addition to being computationally costly, do not account for the sizes of the entities, which explains their relatively poor performance in terms of weighted mean and wNP. The WOWA operators and wNP, on the other hand, provide good compromises between fairness and efficiency, the WOWAs achieving comparable solution quality with significantly lower execution times. 
The performance of the three WOWAs is quite similar in terms of both fairness and computational effort. 
Altogether, 
they appear to offer the best compromise between solution quality, fairness, and computational efficiency, while providing greater flexibility through their parameterization. Note that we are comparing solutions with 3\% optimality gap, i.e. approximate values, which explains in particular why WS is not optimal for the weighted mean.}

\begin{figure}[p]
\centering
\begin{subfigure}[b]{0.49\textwidth}
    \centering
    \resizebox{\linewidth}{!}{%
\begin{tikzpicture}
\begin{axis}[
    xbar,
    width=17cm,
    height=12.26cm,
    xmin=0,
    xmax=0.972108515,
    ytick={0,...,26},
    y dir=reverse,
    nodes near coords,
    nodes near coords align={horizontal},
    nodes near coords style={font=\small},
    tick label style={font=\small},
    label style={font=\small},
    title style={font=\large},
    xmajorgrids=true,
    grid style={dotted,gray},
    enlarge y limits=0.02,
    bar width=5pt,
]
    \addplot coordinates {
          (0.846638452,0)
        (0.7313508816,1)
        (0.5935292523,2)
        (0.7997429956,3)
        (0.7275594419,4)
        (0.8251792115,5)
        (0.7827969942,6)
        (0.7866161616,7)
        (0.762803768,8)
        (0.6268348127,9)
        (0.7835069444,10)
        (0.8265930276,11)
        (0.7422222222,12)
        (0.8383908597,13)
        (0.6848110863,14)
        (0.7858024691,15)
        (0.7638310962,16)
        (0.6846743724,17)
        (0.6712186179,18)
        (0.4242760378,19)
        (0.6249920102,20)
        (0.7594444444,21)
        (0.825,22)
        (0.7086055183,23)
        (0.5875885533,24)
        (0.5352348993,25)
        (0.675,26)
    };
\end{axis}
\end{tikzpicture}%
}
    \caption{WS}
\end{subfigure}
\hfill
\begin{subfigure}[b]{0.49\textwidth}
    \centering
    \resizebox{\linewidth}{!}{%
\begin{tikzpicture}
\begin{axis}[
    xbar,
    width=17cm,
    height=12.26cm,
    xmin=0,
    xmax=0.972108515,
    ytick={0,...,26},
    y dir=reverse,
    nodes near coords,
    nodes near coords align={horizontal},
    nodes near coords style={font=\small},
    tick label style={font=\small},
    label style={font=\small},
    title style={font=\large},
    xmajorgrids=true,
    grid style={dotted,gray},
    enlarge y limits=0.02,
    bar width=5pt,
]
    \addplot coordinates {
        (0.698952664,0)
        (0.7051192538,1)
        (0.7003491289,2)
        (0.7002683232,3)
        (0.6985515975,4)
        (0.7063620072,5)
        (0.7055412149,6)
        (0.7008838384,7)
        (0.7007561302,8)
        (0.6994106468,9)
        (0.7019097222,10)
        (0.7017272558,11)
        (0.7058003977,12)
        (0.7053584745,13)
        (0.700551827,14)
        (0.7635802469,15)
        (0.7004436987,16)
        (0.7015262242,17)
        (0.7004753915,18)
        (0.7050786105,19)
        (0.6980078832,20)
        (0.7072222222,21)
        (0.7695283371,22)
        (0.7158277405,23)
        (0.7094519016,24)
        (0.7506152125,25)
        (0.7,26)
    };
\end{axis}
\end{tikzpicture}%
}
    \caption{Max}
\end{subfigure}

\vspace{0.5em}

\begin{subfigure}[b]{0.49\textwidth}
    \centering
    \resizebox{\linewidth}{!}{%
\begin{tikzpicture}
\begin{axis}[
    xbar,
    width=17cm,
    height=12.26cm,
    xmin=0,
    xmax=0.972108515,
    ytick={0,...,26},
    y dir=reverse,
    nodes near coords,
    nodes near coords align={horizontal},
    nodes near coords style={font=\small},
    tick label style={font=\small},
    label style={font=\small},
    title style={font=\large},
    xmajorgrids=true,
    grid style={dotted,gray},
    enlarge y limits=0.02,
    bar width=5pt,
]
    \addplot coordinates {
         (0.792036462,0)
        (0.7271601597,1)
        (0.682532177,2)
        (0.777967202,3)
        (0.7265444846,4)
        (0.7967741935,5)
        (0.7795108415,6)
        (0.7781565657,7)
        (0.7069910515,8)
        (0.6874684275,9)
        (0.7647569444,10)
        (0.7937192394,11)
        (0.7437037037,12)
        (0.7940103334,13)
        (0.6966629381,14)
        (0.7783950617,15)
        (0.7460533184,16)
        (0.7059706687,17)
        (0.7356776659,18)
        (0.5425630748,19)
        (0.6769761372,20)
        (0.7327777778,21)
        (0.7695283371,22)
        (0.611383296,23)
        (0.5257829978,24)
        (0.4866237882,25)
        (0.675,26)
    };
\end{axis}
\end{tikzpicture}%
}
    \caption{WOWA$_{10}$}
\end{subfigure}
\hfill
\begin{subfigure}[b]{0.49\textwidth}
    \centering
    \resizebox{\linewidth}{!}{%
\begin{tikzpicture}
\begin{axis}[
    xbar,
    width=17cm,
    height=12.26cm,
    xmin=0,
    xmax=0.972108515,
    ytick={0,...,26},
    y dir=reverse,
    nodes near coords,
    nodes near coords align={horizontal},
    nodes near coords style={font=\small},
    tick label style={font=\small},
    label style={font=\small},
    title style={font=\large},
    xmajorgrids=true,
    grid style={dotted,gray},
    enlarge y limits=0.02,
    bar width=5pt,
]
    \addplot coordinates {
      (0.8435289993,0)
        (0.7193187559,1)
        (0.6247658754,2)
        (0.7881358528,3)
        (0.7245744421,4)
        (0.8266129032,5)
        (0.7795108415,6)
        (0.7960858586,7)
        (0.6791875027,8)
        (0.6794291694,9)
        (0.7815972222,10)
        (0.8161474646,11)
        (0.7451851852,12)
        (0.8415654629,13)
        (0.6877740492,14)
        (0.7858024691,15)
        (0.7535533184,16)
        (0.7015262242,17)
        (0.6749223217,18)
        (0.5943310341,19)
        (0.6357062959,20)
        (0.7416666667,21)
        (0.825,22)
        (0.6741610738,23)
        (0.5632829978,24)
        (0.5352348993,25)
        (0.5,26)
     };
\end{axis}
\end{tikzpicture}%
}
    \caption{wNP}
\end{subfigure}

\caption{Utility values for all entities. Entities are ranked by decreasing size, from top to bottom.}
\label{fig:histogrammes-utilites}
\end{figure}
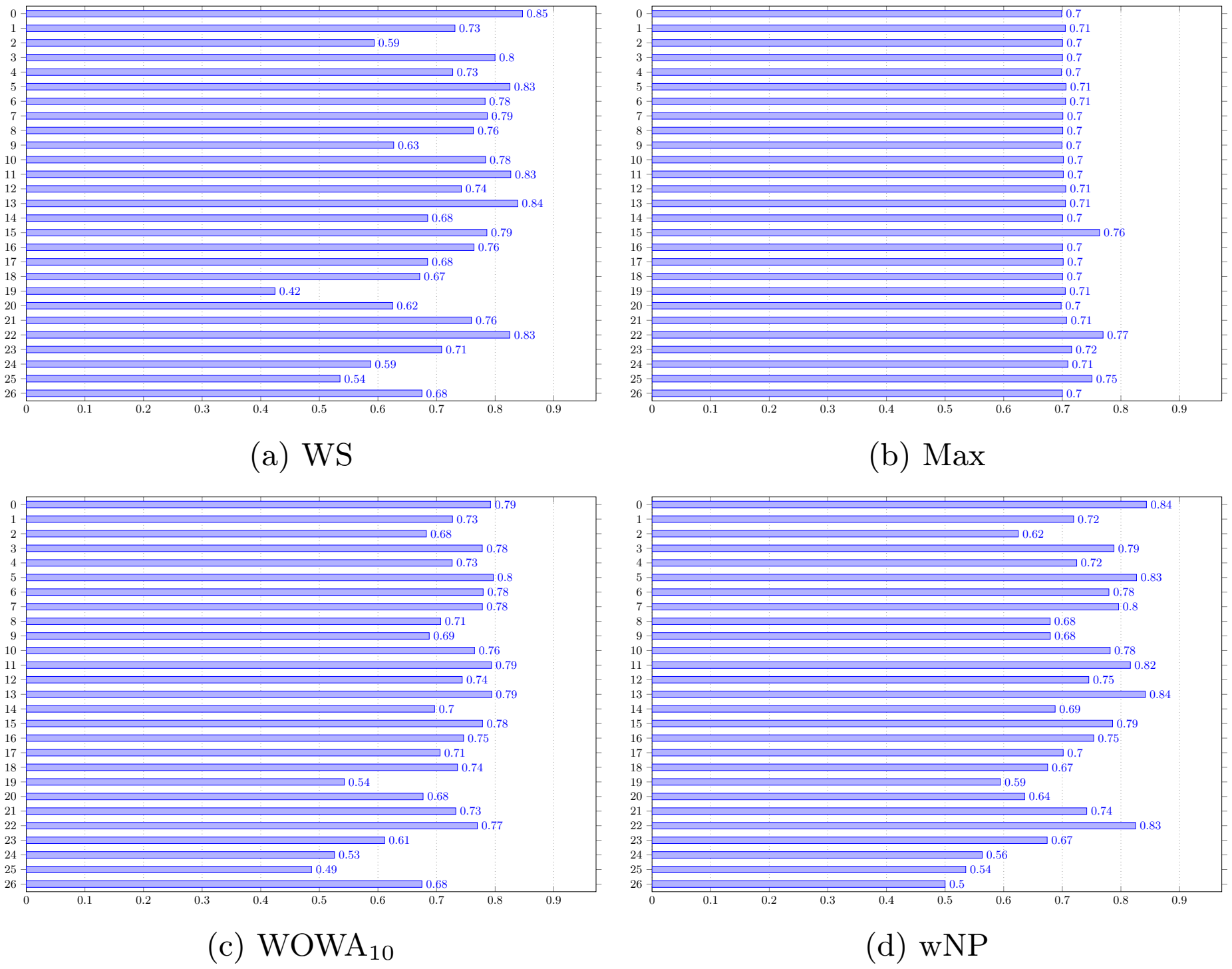

\rev{Figure~\ref{fig:histogrammes-utilites} shows the utility values of all 27 entities within Universit\'e Paris Dauphine - PSL according to the aggregator used. We observe that the distribution of the utilities among entities is least balanced with WS and most balanced with Max, as indicated by their Gini coefficients. The distribution of the utilities with wNP and WOWA appears to be fairer and to take the size of the entities into account better than WS and Max. Furthermore, the distribution of the utilities of the biggest entities is 
better balanced with WOWA than with wNP. Recalling that the computational cost of using wNP is significantly higher than that of using WOWA$_{10}$, the solution obtained with WOWA emerges as a good compromise in terms of fairness and computational efficiency.}

\section{Conclusion}
\label{sec:conc}

In this paper, we proposed an allocation model for a real-world problem arising during university renovation. Our framework considers groups as agents, and considers several aggregation operators in order to combine agents' utilities. Our results show that using WOWA aggregation operators can provide solutions of good quality for our problem with limited computational effort.

As the university renovation is underway, \rev{we are being commissioned to propose alternative solutions for the next time period in order to ensure fairness among entities, 
which will rely on the results above.}
\rev{In addition, we are exploring the release of our different integer linear programming instances} as a benchmark that could be of interest for both linear programming and allocation communities. 

\rev{
\paragraph{Acknowledgments} We are grateful to
Val\'erie Renaudin, Pierre-Fran\c{c}ois Guimont, El Mouhoub Mouhoud and
Bruno Bouchard for committing us to do this study. We also thank Aristide Martin and El\'eonore Senlis for their work in analyzing the 
problem data during a Summer 2026 internship.
}

\nocite{OgryczakPernyWeng12}
\newpage

\bibliographystyle{splncs04}
\bibliography{offices}

\end{document}